\documentclass[11pt,a4paper]{article}
\usepackage[T1]{fontenc}
\usepackage{lmodern}
\usepackage{amsmath,amssymb,amsthm,mathtools}
\usepackage[nopatch=footnote]{microtype}
\usepackage[numbers,sort&compress]{natbib}
\usepackage[a4paper,margin=22mm]{geometry}
\usepackage[hidelinks]{hyperref}
\usepackage{needspace}
\usepackage{enumitem}
\usepackage[utf8]{inputenc}
\usepackage{booktabs}
\newcommand{\paperkeywords}{Graph packing, maximum degree, clique factors}
\hypersetup{
	pdftitle={Packing sufficiently large graphs with one bounded maximum degree},
	pdfauthor={Jifu Lin and Heng Yang},
	pdfkeywords={\paperkeywords},
	colorlinks=true,
	linkcolor=blue,
	filecolor=blue,
	urlcolor=blue,
	citecolor=blue,
}
\usepackage{setspace}
\newtheorem{theorem}{Theorem}[section]
\newtheorem{lemma}[theorem]{Lemma}
\newtheorem{conjecture}{Conjecture}
\newtheorem{proposition}[theorem]{Proposition}
\newtheorem{corollary}[theorem]{Corollary}
\newtheorem{claim}{Claim}[section]
\theoremstyle{definition}
\newtheorem{definition}[theorem]{Definition}
\theoremstyle{remark}

\setlist[itemize]{leftmargin=*,itemsep=3pt,topsep=5pt}
\setlist[enumerate]{leftmargin=*,itemsep=3pt,topsep=5pt}

\allowdisplaybreaks[2]
\title{Packing sufficiently large graphs with one bounded maximum degree}
\author{Jifu Lin\thanks{School of Mathematical Sciences, East China Normal University, Shanghai, China. E-mail: \texttt{jifulin01@163.com}.}
	\and Heng Yang\thanks{School of Mathematical Sciences, East China Normal University, Shanghai, China. E-mail: \texttt{younghmath@163.com}.}}

\date{}
\begin{document}
\maketitle
\vspace{-1.5em}
\begin{abstract}
Two graphs of the same order \emph{pack} if one can relabel their vertices so that their edge sets are disjoint. For each fixed positive integer $k$, we prove that two graphs $G_1,G_2$ of sufficiently large order $n$ pack whenever $\Delta(G_1)\le k$ and $(\Delta(G_1)+1)(\Delta(G_2)+1)\le n+1$. The bound $n+1$ is best possible even when $G_1$ is a perfect matching.
\end{abstract}
\begin{quote}

\end{quote}

\section{Introduction}\label{sec:introduction}
All graphs in this paper are finite and simple. For a graph $G$, let $V(G)$ and $E(G)$ denote the vertex set and edge set, and let $\Delta(G)$ and $\delta(G)$ denote the maximum and minimum degrees. The complement $\overline G$ has vertex set $V(G)$, and two distinct vertices are adjacent in $\overline G$ exactly when those vertices are not adjacent in $G$. Two graphs of the same order \emph{pack} if, after relabelling one of them, their edge sets are disjoint. Thus $G_1$ and $G_2$ pack if and only if $G_1$ is isomorphic to a spanning subgraph of $\overline{G_2}$.

Bollob\'as and Eldridge~\cite{BE78} and, independently, Catlin~\cite{Catlin76,Catlin77} proposed the following degree condition for packing.

\begin{conjecture}[Bollob\'as--Eldridge--Catlin]\label{conj:packing}
	Let $G_1$ and $G_2$ be graphs of order $n$. If $(\Delta(G_1)+1)(\Delta(G_2)+1)\le n+1$, then $G_1$ and $G_2$ pack.
\end{conjecture}

Write $\Delta_i=\Delta(G_i)$ for $i=1,2$. Aigner and Brandt~\cite{AB93} proved Conjecture~\ref{conj:packing} when $\Delta_1\le2$. Alon and Fischer~\cite{AF96} showed independently that, for sufficiently large $n$, a host of minimum degree at least $2n/3$ contains every $n$-vertex graph of maximum degree at most two. For sufficiently large $n$, Csaba, Shokoufandeh and Szemer\'edi~\cite{CSS03} proved Conjecture~\ref{conj:packing} for $\Delta_1=3$. For $\Delta_1=4$ and sufficiently large $n$, Csaba reported a proof in a 2003 manuscript~\cite{Csaba03}, cited in the introduction to his paper on bipartite graphs~\cite{Csaba07}.

For general graphs, Sauer and Spencer~\cite{SS78} proved that $2\Delta_1\Delta_2<n$ suffices for packing. Kaul, Kostochka and Yu~\cite{KKY08} proved that $(\Delta_1+1)(\Delta_2+1)\le 3n/5+1$ suffices when both maximum degrees are at least $300$. Under the product bound in Conjecture~\ref{conj:packing}, Eaton's near-packing theorem~\cite{Eaton00} gives a placement in which the common edges form a matching. In 2009, Kun announced a proof of Conjecture~\ref{conj:packing} for sufficiently large $n$. Allen, B\"ottcher, Kohayakawa and Neve~\cite[Endnote~1]{ABKN26} note that the announcement had yet to be followed by a manuscript.

Cames van Batenburg and Kang~\cite{CvBK18} proved Conjecture~\ref{conj:packing} when $G_1$ is $K_{2,t}$-free and $\Delta_1>17t\Delta_2$, for each integer $t\ge2$. In terms of the host $F=\overline{G_2}$, the product bound is equivalent to $n-\delta(F)\le\lfloor(n+1)/(\Delta_1+1)\rfloor$, since $n-\delta(F)=\Delta_2+1$. Csaba~\cite{Csaba07} improved this minimum-degree threshold for bipartite $G_1$ of fixed maximum degree and sufficiently large order. For bipartite spanning graphs of maximum degree at most $\Delta$, Allen, B\"ottcher, Skokan and Sudakov~\cite[Theorems~1 and~2]{ABSS26} prove that for sufficiently large $n$ and $\Delta_0\le\Delta\le 10^{-3}n^{1/5}$, a degree deficit $n-\delta(F)\le c\,n\log\Delta/\Delta$ suffices, for absolute constants $\Delta_0$ and $c>0$. Their lower-bound examples have $n-\delta(F)\le C\,n\log\Delta/\Delta$ and omit some bipartite spanning graph of maximum degree at most $\Delta$, for an absolute $C>0$. Thus the order $n\log\Delta/\Delta$ is optimal up to constant factors.

We prove Conjecture~\ref{conj:packing} for every fixed upper bound on $\Delta_1$ and all sufficiently large $n$.

\begin{theorem}\label{thm:main}
For every positive integer $k$, there exists an integer $n_0(k)$ with the following property. If $G_1$ and $G_2$ are graphs of the same order $n\ge n_0(k)$ such that $\Delta(G_1)\le k$ and $(\Delta(G_1)+1)(\Delta(G_2)+1)\le n+1$, then $G_1$ and $G_2$ pack.
\end{theorem}

The bound $n+1$ is best possible in general. Let $n=2m$ with $m\ge1$, let $G_1=mK_2$, and let $G_2=K_{m+1}\sqcup(m-1)K_1$, where $\sqcup$ denotes disjoint union, $K_t$ denotes the complete graph on $t$ vertices, and $aK_t$ denotes $a$ disjoint copies of $K_t$. Then $(\Delta(G_1)+1)(\Delta(G_2)+1)=n+2$. The $m+1$ vertices of the clique in $G_2$ form an independent set in $\overline{G_2}$. A perfect matching in $\overline{G_2}$ would have to match all these vertices to the other $m-1$ vertices, which is impossible. Thus $G_1$ and $G_2$ do not pack.

We first add edges to $G_1$ until no further edge can be added without increasing its maximum degree $d=\Delta(G_1)$. It suffices to embed this larger graph into $\overline{G_2}$, since deleting the added edges then gives the desired packing. Let $q=d+1$. We separate the components isomorphic to $K_q$ from the remaining graph $G$. On the host side, we find a partition into $q$-vertex cliques and one smaller clique. The two parts of the proof differ in how they use this partition.

If $G$ is large, we select some whole host cliques so that the selected vertices, together with the smaller clique, still form a sufficiently dense host. We assign the vertices of $G$ and just enough $K_q$-components to equally sized parts of this host. The assignment respects the adjacencies needed for an embedding. A blow-up lemma then turns it into an actual embedding. Each unused host clique receives one remaining $K_q$-component.

If $G$ has bounded order, we instead find a complete $q$-partite subgraph in the host and embed $G$ by assigning one vertex color to each part. The complete multipartite subgraph is chosen so that its unused vertices can be grouped into $q$-cliques, including a clique through the vertices of the smaller host clique. This leaves precisely enough cliques for the remaining components.

Section~\ref{sec:inputs} contains notation, preliminary reductions, and the external results used in the proof. Section~\ref{sec:allocation} handles the case in which $G$ is large. Section~\ref{sec:fractional} develops the finite construction for bounded $|G|$ and completes the proof of Theorem~\ref{thm:main}.

\section{Preliminaries}\label{sec:inputs}
For a vertex $v$ of $G$, $N_G(v)$ is its set of neighbors and $N_G[v]=N_G(v)\cup\{v\}$. For a set $U$, $N_G(U)$ is the union of its vertices' neighbor sets; $G[U]$ is the subgraph induced by $U$. We omit the subscript when the graph is clear. A clique is a set of pairwise adjacent vertices; $K_t$ is a clique of order $t$. A $K_t$-factor is a collection of disjoint copies of $K_t$ covering all vertices. For positive integers $q$ and $\ell$, let $K_q(\ell)$ denote a complete $q$-partite graph with $\ell$ vertices in each part. For a positive integer $m$, let $[m]=\{1,\ldots,m\}$. An embedding of a graph $H$ into a graph $F$ is an injective map $\phi:V(H)\to V(F)$ such that $\phi(u)\phi(v)\in E(F)$ whenever $uv\in E(H)$. An embedding need not preserve nonedges. It is \emph{spanning} if every vertex of $F$ is an image of a vertex of $H$. The distance between two vertices is the length of a shortest path between them, and is infinite if the vertices lie in different components. For a vertex set $U$, let $B_t(U)$ be the set of vertices at distance at most $t$ from at least one vertex of $U$. We abbreviate $B_t(\{v\})$ as $B_t(v)$. The order of $G$ is $|V(G)|$, also denoted by $|G|$.

Let $T$ be a graph on $[m]$. A homomorphism from $H$ to $T$ is a map $\psi:V(H)\to V(T)$ such that $\psi(u)\psi(v)\in E(T)$ for every edge $uv\in E(H)$. Distinct nonadjacent vertices of $H$ may have the same image. Since $T$ has no loops, each preimage $\psi^{-1}(i)$ is an independent set in $H$. For $P\subseteq V(H)$, a \emph{partial homomorphism} from $H$ to $T$ is a map $\psi_0:P\to[m]$ that preserves every edge of $H[P]$. An extension is a homomorphism $\psi:H\to T$ satisfying $\psi(v)=\psi_0(v)$ for every $v\in P$. The integers in $[m]$ are called the labels of the vertices of $T$. Assigning $v$ the label $i$ means defining $\psi(v)=i$. The \emph{load} of $i$ is the number $|\psi^{-1}(i)|$ of vertices assigned to $i$.

For a real number $x$, let $x_+=\max\{x,0\}$. The notation $g(n)=O_c(f(n))$ means $|g(n)|\le C(c)|f(n)|$ for all sufficiently large $n$, where $C(c)$ depends only on the fixed parameters $c$. The notation $g(n)=o(f(n))$ means $g(n)/f(n)\to0$ as $n\to\infty$ in the limit under consideration.

A proper vertex coloring assigns different colors to adjacent vertices. It is \emph{equitable} when the sizes of its color classes differ by at most one.

\begin{theorem}[{Hajnal--Szemer\'edi~\cite{HS70}}]\label{thm:HS}
Let $t$ be a positive integer. Every graph of maximum degree at most $t-1$ has a proper equitable $t$-coloring. In particular, every graph on $t\ell$ vertices with minimum degree at least $(t-1)\ell$ has a $K_t$-factor.
\end{theorem}
For the clique-factor assertion, the complement of the graph on $t\ell$ vertices has maximum degree at most $\ell-1$. An equitable $\ell$-coloring of the complement gives $\ell$ classes of size $t$, each a clique in the original graph. A short proof of the coloring theorem appears in~\cite[Theorem~2.4]{KK08}.

For the packing problem let $d=\Delta(G_1)$, $q=d+1$, $R=G_2$, and $F=\overline R$. We call edges of $R$ red and edges of $F$ blue. These edge colors always refer to complementary graphs, not to a vertex coloring. The desired packing is a spanning embedding into the blue graph. Since degrees are integers, the product bound in Theorem~\ref{thm:main} is equivalent to
\begin{equation}\label{eq:threshold}
\Delta(R)\le\left\lfloor\frac{n+1}{q}\right\rfloor-1.
\end{equation}
We first record the consequence of \eqref{eq:threshold} for clique factors.

\begin{proposition}\label{prop:initial-tiling}
Let $q\ge2$ and $n=qN+r$, where $0\le r<q$. Let $R$ be a graph on $n$ vertices with $\Delta(R)\le\lfloor(n+1)/q\rfloor-1$, and let $F=\overline R$. Edges of $R$ are red and edges of $F$ are blue. Then $F$ has a partition into $N$ blue $K_q$'s and one blue clique $S$ of order $r$. The set $S$ is empty if $r=0$. In either case $\Delta(R)\le N$.
\end{proposition}
\begin{proof}
If $r\le q-2$, then $\Delta(R)\le N-1$ by \eqref{eq:threshold}. Choose $S$ greedily. After $j<r$ vertices have been chosen, their closed red neighborhoods contain at most $j(\Delta(R)+1)\le jN<n$ vertices. A vertex outside their union is distinct from, and blue-adjacent to, all chosen vertices. This constructs $S$; when $r=0$ there is nothing to choose. The remaining blue graph has $qN$ vertices and minimum degree at least $qN-1-(N-1)=(q-1)N$, so, by Theorem~\ref{thm:HS}, the remaining graph has a $K_q$-factor.

If $r=q-1$, then $\Delta(R)\le N$ by \eqref{eq:threshold}. Adjoin one new vertex joined in blue (that is, in the augmented graph $F$) to every original vertex. The augmented blue graph has $q(N+1)$ vertices and minimum degree at least $q(N+1)-1-N=(q-1)(N+1)$. By Theorem~\ref{thm:HS}, it has a $K_q$-factor. Let $S$ consist of the $q-1$ original vertices in the factor clique containing the new vertex. Then $F[S]\cong K_{q-1}$, and the other $N$ cliques form a $K_q$-factor of $F-S$.
\end{proof}

An induced $P_3$ is a path on three vertices $a,b,c$ with edges $ab,bc$ and no edge $ac$. Its center is $b$, and its endpoints are $a$ and $c$. The following definition describes the local changes needed later.
\begin{definition}\label{def:flexible}
Let $d\ge2$. In a graph of maximum degree at most $d$, a vertex is \emph{deficient} if its degree is less than $d$. It is \emph{flexible} if it is deficient or if it is the center of one induced $P_3$ and an endpoint of another.
\end{definition}

\begin{proposition}\label{prop:saturation}
Let $H$ have maximum degree at most $d$, and suppose that adding any missing edge to $H$ would create a vertex of degree greater than $d$. Then the deficient vertices of $H$ form a clique. If $d\ge2$, every vertex of $H$ outside the components isomorphic to $K_q$ is flexible.
\end{proposition}
\begin{proof}
Two nonadjacent deficient vertices would allow one more edge, so none exist. Consider a vertex $v$ of degree $d$. If its neighborhood is a clique, then $N[v]$ induces $K_q$. Every vertex in this clique already has degree $d$, so it is an entire component.

Otherwise $v$ is the center of an induced three-vertex path. If $v$ were not an endpoint of any such path, each neighbor of $v$ would have all its neighbors in $N[v]$, since a neighbor outside $N[v]$ would form such a path. Thus $N[v]$ would be a component on $q$ vertices. If it were not complete, the endpoints of a missing edge would both have degree at most $q-2=d-1$, contrary to the first assertion. Hence every vertex of degree $d$ outside the $K_q$-components has both required paths, as claimed.
\end{proof}

For disjoint nonempty vertex sets $A,B$, their edge density is the number of edges between them divided by $|A||B|$. A pair is $\epsilon$-regular if every $A'\subseteq A$, $B'\subseteq B$ with $|A'|\ge\epsilon|A|$, $|B'|\ge\epsilon|B|$ has density differing from that of $A,B$ by at most $\epsilon$. We use the following established results without reproducing their proofs.

\begin{theorem}[Degree form of the regularity lemma, {\cite[Lemma~4.3]{HT20}}]\label{thm:regularity}
For every $\epsilon>0$ and positive integer $m_0$, there are positive integers $M_0,n_0$ with the following property. If $F$ is a graph on $n\ge n_0$ vertices and $0<\rho<1$, there are a spanning subgraph $F'\subseteq F$ and a partition $W_0,W_1,\ldots,W_M$ of $V(F)$ with the following properties.
\begin{enumerate}[label=(\roman*)]
\item $m_0\le M\le M_0$, $|W_0|\le\epsilon n$, and $|W_1|=\cdots=|W_M|=m$ for some positive integer $m$;
\item $F'[W_i]$ has no edges for every $i\in[M]$;
\item for every $1\le i<j\le M$, the pair $(W_i,W_j)$ in $F'$ is $\epsilon$-regular and has density either zero or at least $\rho$;
\item $\deg_{F'}(v)>\deg_F(v)-(\rho+\epsilon)n$ for every $v\in V(F)$.
\end{enumerate}
The sets $W_1,\ldots,W_M$ are called \emph{clusters}, and $W_0$ is the \emph{exceptional set}.
\end{theorem}
Hyde and Treglown test subsets of sizes strictly greater than the specified fractions of the two parts~\cite[Definition~4.1 and Lemma~4.3]{HT20}. Apply their lemma with the same $m_0,\rho$ and with $\epsilon'=\min\{\epsilon/2,1/2\}$. Each pair of subsets tested here has sizes strictly greater than the $\epsilon'$ fractions, so its density differs from the original density by less than $\epsilon'$. Their exceptional set has size at most $\epsilon'n$ and their degree loss is less than $(\rho+\epsilon')n$. The common cluster size, absence of edges inside main clusters and cutoff $\rho$ are precisely (i)--(iii). In the source, $M_0$ and $n_0$ depend on $\epsilon',m_0$ and are uniform in $\rho$. See~\cite{Sz78,KS96} for further background.

For a vertex $x\in V(H)$, an \emph{allowed image set} is a specified set $I_x\subseteq V(F)$ imposing the requirement $\phi(x)\in I_x$ on the embedding $\phi:H\to F$. The choice $I_x=V(F)$ imposes no restriction. When $x$ is assigned to a host part $V_i$, we take $I_x\subseteq V_i$. The choice $I_x=V_i$ then allows every vertex in that part.

The graph $T$ in the next theorem records which pairs of parts may contain edges of $H$ and must be regular in $F$. Its spanning subgraph $T'$ records the pairs that also satisfy a minimum-degree condition. Given a partition $V(H)=X_1\cup\cdots\cup X_M$ and a graph $T'$ on $[M]$, a set $B_i\subseteq X_i$ is a \emph{buffer set} if, for every $x\in B_i$ and all $y\in X_j$, $z\in X_k$ satisfying $xy,yz\in E(H)$, we have $ij,jk\in E(T')$. Here $i,j,k\in[M]$ need not be ordered; the indices $i$ and $k$, and the vertices $x$ and $z$, may coincide. Under condition (i) below, $i\ne j$ and $j\ne k$. A family of such sets with $|B_i|\ge\alpha|X_i|$ is an $(\alpha,T')$-buffer in \cite{ABHKP25}.

If an $\epsilon_B$-regular pair $(V_i,V_j)$ has density at least $p$, then every $A\subseteq V_i$ and $B\subseteq V_j$ with $|A|\ge\epsilon_B|V_i|$ and $|B|\ge\epsilon_B|V_j|$ have density at least $p-\epsilon_B$. This is the lower density condition used in the source of the next theorem.

\begin{theorem}[{Allen, B\"ottcher, H\`an, Kohayakawa and Person~\cite[Lemma~7.1]{ABHKP25}}]\label{thm:blowup}
Let $D,L$ be positive integers and let $\alpha,\zeta,p>0$. There exist $\epsilon_B,\lambda_B>0$, independent of $M$, such that for every fixed positive integer $M$ and every sufficiently large integer $N$ the following holds. Let $T'$ be a spanning subgraph of a graph $T$ on $[M]$ with $\Delta(T')\le L$. Let $H$ and $F$ have vertex partitions $X_1,\ldots,X_M$ and $V_1,\ldots,V_M$, respectively, with $|X_i|=|V_i|=N$ for every $i\in[M]$. Suppose that the following conditions hold.
\begin{enumerate}[label=(\roman*)]
\item $\Delta(H)\le D$, every $X_i$ is independent, and an edge of $H$ between $X_i$ and $X_j$ can occur only if $ij\in E(T)$.
\item For every $ij\in E(T)$, the pair $(V_i,V_j)$ in $F$ is $\epsilon_B$-regular and has density at least $p$. If $ij\in E(T')$, then every vertex of $V_i$ has at least $pN$ neighbors in $V_j$ and every vertex of $V_j$ has at least $pN$ neighbors in $V_i$.
\item For each $i\in[M]$, there is a buffer set $B_i\subseteq X_i$ with $|B_i|\ge\alpha N$.
\item For each $x\in X_i$, an allowed image set $I_x\subseteq V_i$ has size at least $\zeta N$. For each $i\in[M]$, at most $\lambda_BN$ vertices $x\in X_i$ have $I_x\ne V_i$.
\end{enumerate}
Then there is a spanning embedding $\phi:H\to F$ such that $\phi(x)\in I_x$ for every $x\in V(H)$.
\end{theorem}

In the notation of~\cite[Lemma~7.1]{ABHKP25}, take the number of parts $r$ and its upper bound $r_1$ both equal to $M$, the balance parameter $\kappa=1$, and the total order $n_{\rm BL}=MN$. Each part has size $N=n_{\rm BL}/(\kappa r_1)$, as required. The source's maximum-degree bounds are $D$ for $H$ and $L$ for $T'$, and its density parameter is $p$. Condition (ii) gives lower density $p-\epsilon_B$ on all tested subsets and minimum degree at least $(p-\epsilon_B)N$ in both directions on $T'$. By (iii), both edges of every two-edge walk starting at a buffer vertex use pairs in $T'$. In (iv) the source's restriction fraction is $\lambda_B$ and its minimum relative image size is $\zeta$. The source chooses $\epsilon_B,\lambda_B$ before $r_1$. Only its lower bound on $n_{\rm BL}$ depends additionally on $M$.

\begin{theorem}[{Brouwer~\cite[Satz~4]{Brouwer11}}]\label{thm:brouwer}
For every positive integer $M$, every continuous map $f:[-1,1]^M\to[-1,1]^M$ has a fixed point.
\end{theorem}
The closed cube is an $M$-dimensional cell, so Brouwer's formulation applies to this domain.

\begin{theorem}[{Hall~\cite[Theorem~1]{Hall35}}]\label{thm:hall}
Let $G$ be a finite bipartite graph with parts $A,B$. There is a matching covering $A$ if and only if $|N_G(U)|\ge|U|$ for every $U\subseteq A$.
\end{theorem}
This is Hall's theorem on distinct representatives applied to the family $(N_G(a))_{a\in A}$.

\begin{proposition}[{\cite[Theorem~16.5 and (21.12)--(21.13)]{Billingsley95}}]\label{prop:probability}
If random variables $X_j$ converge almost surely to $X$ and satisfy $|X_j|\le C$ for a fixed finite $C$, then $\mathbb E X_j\to\mathbb E X$. If $Y\ge0$ and $u>0$, then $\Pr(Y\ge u)\le\mathbb EY/u$. If $X$ has finite variance and $u>0$, then
\[
\Pr(|X-\mathbb EX|\ge u)\le\frac{\operatorname{Var}X}{u^2}.
\]
\end{proposition}
\begin{lemma}[{Hoeffding~\cite{Hoeffding63}}]\label{lem:concentration}
Let $b>0$, let $t\ge1$ be an integer, and let $u>0$. Sample $t$ elements uniformly without replacement from a finite population of at least $t$ numbers in $[0,b]$, and let $X$ be their sum. Then
\[
\Pr(|X-\mathbb EX|\ge u)\le2\exp\!\left(-\frac{2u^2}{tb^2}\right).
\]
Each one-sided bound has the same exponential term with coefficient one.
\end{lemma}

After scaling by $1/b$, Hoeffding's comparison for sampling without replacement bounds the exponential moment by the corresponding moment for $t$ independent draws with replacement. The exponential-moment bound in the proof of his Theorem~1 then gives the upper tail \cite[Theorems~1 and~4]{Hoeffding63}. Replacing each population value $x$ by $b-x$ gives the lower tail. Adding the two bounds proves the claim.

\section{Graphs with many flexible vertices}\label{sec:allocation}
Throughout this section $d\ge2$ is fixed and $q=d+1$. In the allocation and embedding arguments, $M$ is the number of labels or clusters, and $N$ is the common size of a retained cluster in Section~\ref{sec:robust}. We first find a homomorphism with equal preimage sizes and then embed each preimage into its prescribed cluster. In Section~\ref{sec:sampling}, $N$ counts the cliques of a given factor. Sampling whole cliques will allow us to apply the embedding result when the non-clique part of the graph is large.

\subsection{A balanced homomorphism}

\begin{lemma}\label{lem:allocation}
Let \(d\ge2\), \(q=d+1\), and \(0<\gamma\le1\). There are \(\eta,\kappa>0\), independent of \(M\), such that the following holds for every fixed \(M\) and sufficiently large \(n\) divisible by \(M\). Let \(T\) be a graph on \([M]\) with $s:=\max_i|[M]\setminus N_T(i)|\le(1/q+\eta)M.$ Let \(H\) be an \(n\)-vertex graph with maximum degree at most \(d\) and at least \(\gamma n\) flexible vertices. Let $V_0\subseteq V(H)$ and let $\psi_0:H[V_0]\to T$ be a partial homomorphism satisfying
\[
|\psi_0^{-1}(i)|\le\kappa n/(2M)\qquad(i\in[M]).
\]
 Then $\psi_0$ extends to a homomorphism $\psi:H\to T$ such that $|\psi^{-1}(i)|=n/M$ for every $i\in[M]$.
\end{lemma}

\begin{proof}
For each ordered pair of labels $(i,j)$ we reserve a set $C_{ij}$ of vertices that can later be moved from $i$ to $j$ while their neighbors keep their labels. We assign the remaining vertices in random order, using label weights to influence their choices. Flexible vertices give an expected gain in weight that yields \eqref{eq:support}. At a fixed point this inequality bounds the deviations of the expected loads from $n/M$. A variance estimate then yields one assignment with small integer errors in every load. The sets $C_{ij}$ provide the moves that correct these errors exactly.

Choose
\[
p_d=\frac1{(3q)!(2d+1)},\qquad \eta=\min\left\{\frac{\gamma p_d}{4d},\frac1{4dq}\right\},\qquad \kappa=\frac{\gamma p_d}{16(q+q^4)}.
\]
These constants depend only on $d,\gamma$. In particular, $ds\le(1-3/(4q))M<M$. If at most $d$ neighbors of a vertex have already been assigned images in $T$, the union of the nonneighborhoods of those images has size at most $ds<M$. Hence at least one vertex of $T$ is adjacent to all those images, and hence can be assigned to the unassigned vertex while preserving all edges to vertices already assigned.

For each ordered pair of distinct labels $(i,j)$, choose a set $C_{ij}$ of $k=\lceil5n^{2/3}\rceil$ flexible vertices. Let $\mathcal{C}=\bigcup_{i\ne j}C_{ij}$. Choose all vertices in these sets at mutual distance at least five and at distance at least four from $V_0$. Indeed, summing the bounds $|\psi_0^{-1}(i)|\le\kappa n/(2M)$ for $i\in[M]$ gives $|V_0|\le\kappa n/2$, and $ |B_3(V_0)|\le(1+d+d^2+d^3)|V_0| \le q^4\kappa n/2<\gamma n/32.$ After a vertex $c$ has been chosen, exclude $B_4(c)$ from further choices; its size is at most $1+d+d^2+d^3+d^4$. There are $M(M-1)\lceil5n^{2/3}\rceil$ vertices to choose, so the additional exclusions total $O_{d,M}(n^{2/3})=o(n)$. Since $H$ has at least $\gamma n$ flexible vertices, all sets $C_{ij}$ can be chosen for large $n$.

We claim that $N_T(i)\cap N_T(j)$ contains a clique of order $d-1$. If $t\le d-2$ clique vertices have already been chosen, the next label must be adjacent to $i,j$ and those $t$ vertices. The union of their nonneighborhoods has size at most $(t+2)s\le ds<M$, so their common neighborhood is nonempty. Any label in their common neighborhood is distinct from the previous labels, since $T$ has no loops. This proves the claim by induction.

By the distance requirements imposed on the sets $C_{ij}$, no edge joins two different closed neighborhoods $N_H[c]$ with $c\in \mathcal{C}$, nor does any edge join one of them to $V_0$. We may therefore extend $\psi_0$ independently on each such neighborhood. For every $c\in C_{ij}$, assign $c$ to $i$. If $\deg_H(c)\le d-1$, map its neighbors injectively into the clique just constructed. If $\deg_H(c)=d$, flexibility gives two nonadjacent neighbors of $c$; map these two to one clique vertex and the other $d-2$ neighbors to the other clique vertices. This preserves the edges between neighbors of $c$, since the only pair that shares a label is nonadjacent. Each neighbor label is adjacent to both $i$ and $j$, so the edges incident to $c$ are preserved. In particular, changing only $c$'s label from $i$ to $j$ will still preserve every edge incident to $c$.

Let $P=V_0\cup\bigcup_{c\in \mathcal{C}}N_H[c]$. The new vertices number at most $qM(M-1)k=o(n)$. Since $\left|\bigcup_{c\in \mathcal{C}}N_H[c]\right|\leq \kappa n/(2M)$ for sufficiently large $n$ and  $|V_0|\le\kappa n/2$, the prescribed maps together define a partial homomorphism $\psi:H[P]\to T$ satisfying
\begin{equation}\label{eq:prescription-caps}
|\psi^{-1}(i)|\le\kappa n/M\quad(i\in[M]),\qquad |P|\le\kappa n.
\end{equation}

We next obtain nearly equal class sizes by a random greedy assignment. Let $\mathbf w=(w_1,\ldots,w_M)$ be a real weight vector and let $\varepsilon>0$. For every $v\in V(H)$, choose independent uniform random variables $U_v,\rho_v\in[0,1]$. The variables $U_v$ determine the processing order. The variables $\rho_v$ allow some nearby vertices to use the same perturbations. Also choose independent random perturbations $\xi_{v,i}$, uniform on $[-\varepsilon,\varepsilon]$, for all $v\in V(H),i\in [M]$. All variables just specified are mutually independent. Almost surely the $U_v$ values are pairwise distinct, as are the $\rho_v$ values. On the exceptional zero-probability event, break ties by a fixed rule; this changes neither any probability nor any expectation below. Let $\sigma(v)$ be the vertex of $N_H[v]$ with the smallest value of $\rho$. Keep the prescribed images and process the other vertices in increasing order of $U_v$. A label $i$ is \emph{admissible for $v$} if $i\psi(u)\in E(T)$ for every neighbor $u$ of $v$ already assigned an image. At least one admissible label for $v$ exists because $ds<M$. When $v$ is processed, assign it an admissible label $i$ with maximum \emph{perturbed weight} $w_i+\xi_{\sigma(v),i}$. If there is a tie, choose the smallest label. Consequently, two vertices with the same $\sigma$ and the same admissible labels make the same choice.

For this estimate only, order the label indices so that $w_1\ge\cdots\ge w_M$. Define
\[
b_j=w_{js+1}\ (0\le j\le d),\quad B=\frac1q\sum_{j=0}^d b_j,\quad R_w=b_0-b_d,\quad A_w=\frac1M\sum_{i=1}^M(b_d-w_i)_+.
\]
The indices $js+1$ lie in $[M]$ because $js\le ds<M$. If $v$ has $j$ already assigned neighbors, at most $js$ labels are forbidden, so some admissible label $i$ for $v$ satisfies $i\le js+1$ and $w_i\ge b_j$. The chosen label maximizes the perturbed weight, and each perturbation has absolute value at most $\varepsilon$. Consequently
\begin{equation}\label{eq:baseline-j}
w_{\psi(v)}\ge b_j-2\varepsilon
\end{equation}
whenever $v$ has $j$ previously assigned neighbors. If an unprescribed vertex $v$ has degree $m$ and no prescribed neighbor, its position among the $m+1$ vertices of $N_H[v]$ in increasing order of $U$ is uniform. Thus its number $J$ of earlier neighbors is uniform on $\{0,\ldots,m\}$. The averages of initial segments of the nonincreasing sequence $b_0,\ldots,b_d$ are nonincreasing. Averaging \eqref{eq:baseline-j} over $J$ therefore gives
\[
\mathbb E[w_{\psi(v)}]\ge \frac1{m+1}\sum_{j=0}^m(b_j-2\varepsilon) \ge \frac1q\sum_{j=0}^d b_j-2\varepsilon=B-2\varepsilon.
\]

\begin{claim}\label{cl:weight-gain}
If $v$ is flexible and at distance greater than three from $P$, then $\mathbb E[w_{\psi(v)}]\ge B+p_dR_w-4\varepsilon$.
\end{claim}
\begin{proof}
If $v$ has degree $m<d$, then
\[
\frac1{m+1}\sum_{j=0}^m b_j \ge\frac1d\sum_{j=0}^{d-1}b_j =B+\frac1{dq}\sum_{j=0}^{d-1}(b_j-b_d) \ge B+\frac{R_w}{dq}\ge B+p_dR_w.
\]
Combining this with \eqref{eq:baseline-j} proves the claim in this case.

Now suppose $v$ has degree $d$. By flexibility, $v$ is an endpoint of one induced three-vertex path and the center of another. We describe events $E_1,\ldots,E_d$, each of probability at least $p_d$. On $E_j$, $v$ has exactly $j$ earlier neighbors but receives weight at least $b_{j-1}-4\varepsilon$, instead of the general lower bound $b_j-2\varepsilon$ from \eqref{eq:baseline-j}.

First choose an induced path $a,b,v$ in this order. Let $E_1$ be the event that $a,b,v$ are the first three vertices, in this order, among $N_H[a]\cup N_H[b]\cup N_H[v]$ in the $U$-ordering. Every vertex of this union is within distance three of $v$ and hence lies outside $P$. Every neighbor of $a$ is processed after $a$, so all $M$ labels are admissible for $a$ and $w_{\psi(a)}\ge b_0-2\varepsilon$. The only earlier neighbor of $b$ is $a$, and the only earlier neighbor of $v$ is $b$, since $av\notin E(H)$. The edge $ab$ ensures that $\psi(a)$ is adjacent to $\psi(b)$ in $T$. Thus $\psi(a)$ is admissible when $v$ is processed. Maximizing the perturbed weight at $v$ gives $w_{\psi(v)}\ge w_{\psi(a)}-2\varepsilon\ge b_0-4\varepsilon$.

For $2\le j\le d$, fix two nonadjacent neighbors $u,z$ of $v$ and $j-2$ further distinct neighbors $w_1,\ldots,w_{j-2}$ in a fixed order. Put $D=N_H[u]\cup N_H[z]\cup N_H[v]$. Define $E_j$ by two requirements. First, the initial vertices of $D$ in the $U$-ordering are
\[
u,\ z,\ w_1,\ldots,w_{j-2},\ v
\]
in the indicated order, with the list of $w_i$ empty when $j=2$. Second, $\rho_v$ is the minimum of the $\rho$-values on $N_H[u]\cup N_H[z]$. The entire set $D$ lies outside $P$. At the step for $u$, every neighbor of $u$ is still unprocessed. At the step for $z$, only $u$ has appeared in $D$, and $uz\notin E(H)$. Both vertices therefore have admissible set $[M]$. Since $v$ belongs to both closed neighborhoods, the second requirement gives $\sigma(u)=\sigma(z)=v$. They maximize the same values $w_i+\xi_{v,i}$ on the same set with the same tie rule, so $\psi(u)=\psi(z)$.

The earlier neighbors of $v$ are exactly $u,z,w_1,\ldots,w_{j-2}$. Their images occupy at most $j-1$ labels, whose nonneighborhoods exclude at most $(j-1)s$ possible labels. Hence \eqref{eq:baseline-j}, with this bound on the number of forbidden labels, gives $w_{\psi(v)}\ge b_{j-1}-2\varepsilon$.

Each order requirement allows at least one full ordering of a set of at most $3q$ vertices, so its probability is at least $1/(3q)!$. For $j\ge2$, the two closed neighborhoods share $v$, so their union has at most $2(d+1)-1=2d+1$ vertices. The independent requirement on their minimum $\rho$-value has probability at least $1/(2d+1)$. Consequently $\Pr(E_j)\ge p_d$ for each $j\in[d]$. Writing $J$ for the number of earlier neighbors of $v$, we have $E_j\subseteq\{J=j\}$, so the events are pairwise disjoint. On every outcome the baseline is at least $b_J-4\varepsilon$, and on $E_j$ it increases by at least $b_{j-1}-b_j$. Since $J$ is uniform on $\{0,\ldots,d\}$, it follows that
\[
\mathbb E[w_{\psi(v)}] \ge \frac1q\sum_{j=0}^d b_j +p_d\sum_{j=1}^d(b_{j-1}-b_j)-4\varepsilon =B+p_dR_w-4\varepsilon.
\]
\end{proof}

For each $i$, let $\mu_i(\mathbf w)=|\psi^{-1}(i)|$ be the random load and let $\Phi_i(\mathbf w)=n^{-1}\mathbb E\mu_i(\mathbf w)$. The usual scalar product of $\mathbf w$ with the vector $\Phi(\mathbf w)$ of expected load fractions satisfies
\[
\mathbf w\cdot \Phi(\mathbf w) =\frac1n\mathbb E\sum_{i=1}^M w_i\mu_i(\mathbf w) =\frac1n\sum_{v\in V(H)}\mathbb E[w_{\psi(v)}].
\]
At most $d|P|$ unprescribed vertices have a prescribed neighbor. For each of them \eqref{eq:baseline-j} gives at least $b_d-2\varepsilon\ge B-R_w-2\varepsilon$. A prescribed vertex with label $i$ has weight at least $B-R_w-(b_d-w_i)_+$. The sum of the last terms over prescribed vertices is at most $\sum_i(\kappa n/M)(b_d-w_i)_+=\kappa n A_w$, by \eqref{eq:prescription-caps}. Finally, at most $|B_3(P)|\le q^4|P|$ flexible vertices are within distance three of $P$, so at least $\gamma n-q^4|P|$ can use Claim~\ref{cl:weight-gain}. Adding the estimates and allowing error $4\varepsilon$ at each vertex therefore gives
\[
\begin{aligned}
n\,\mathbf w\cdot \Phi(\mathbf w) &\ge nB-(d+1)|P|R_w-\kappa n A_w +(\gamma n-q^4|P|)p_dR_w-4n\varepsilon.
\end{aligned}
\]
Since $|P|\le\kappa n$, $d+1=q$, and $p_d\le1$, division by $n$ bounds the scalar product below by $B+\gamma p_dR_w-(q+q^4)\kappa R_w-\kappa A_w-4\varepsilon$.

Compare $B$ with $\overline w=M^{-1}\sum_iw_i$. Divide the ordered labels into $d$ consecutive blocks of length $s$ and one final block of length $M-ds$. The largest weight in block $j+1$ is $b_j$ for $0\le j\le d$. Replacing every weight by the largest weight in its block gives the average $L=M^{-1}\bigl(s\sum_{j=0}^{d-1}b_j+(M-ds)b_d\bigr) =b_d+(s/M)\sum_{j=0}^{d-1}(b_j-b_d)$. No weight decreases, and the final block alone gains $\sum_i(b_d-w_i)_+$ in total because all weights below $b_d$ lie in that block. Hence $L-\overline w\ge A_w$. Moreover,
\[
L-B=\left(\frac{s}{M}-\frac1q\right) \sum_{j=0}^{d-1}(b_j-b_d) \le d\eta R_w.
\]
It follows that $B-\overline w\ge A_w-d\eta R_w$. For $\mathbf u=(1/M,\ldots,1/M)$, we conclude that
\begin{equation}\label{eq:support}
\begin{aligned}
\mathbf w\cdot(\Phi(\mathbf w)-\mathbf u) &\ge [\gamma p_d-d\eta-(q+q^4)\kappa]R_w +(1-\kappa)A_w-4\varepsilon\\
&\ge -4\varepsilon,
\end{aligned}
\end{equation}
because the coefficient of $R_w$ is at least $(11/16)\gamma p_d$ and $1-\kappa>0$.

\begin{claim}\label{cl:continuous-load}
The map $\Phi\colon[-1,1]^M\to[0,1]^M$ is continuous.
\end{claim}
\begin{proof}
Fix $\mathbf w$. For each vertex $a$ and distinct labels $i,j$, the equality $w_i+\xi_{a,i}=w_j+\xi_{a,j}$ has probability zero, because $\xi_{a,i}$ and $\xi_{a,j}$ are independent continuous random variables. There are only finitely many such equalities. Hence with probability one, every comparison is strict at $\mathbf w$. Fix one such realization of the order and all perturbations. There is a neighborhood of $\mathbf w$ in which all comparisons have the same signs, since each compares two continuous affine functions and there are finitely many comparisons.

Run the procedure at $\mathbf w$ and at any $\mathbf w'$ in that neighborhood using the same realization. The prescribed labels are identical. If the labels agree through the previous vertex, the next vertex has the same admissible labels in both runs and chooses the same one, because their perturbed weights have the same order. Induction gives identical assignments. Thus for any sequence $\mathbf w_j\to\mathbf w$, the normalized loads converge almost surely to the normalized loads at $\mathbf w$. All these variables lie in $[0,1]$, so Proposition~\ref{prop:probability} gives $\Phi_i(\mathbf w_j)\to \Phi_i(\mathbf w)$ for every $i$.
\end{proof}

Define $\operatorname{clip}(x)=\max\{-1,\min\{1,x\}\}$ for real $x$, and apply it coordinatewise to vectors. By Claim~\ref{cl:continuous-load}, the map $f(\mathbf w)=\operatorname{clip}\bigl(\mathbf w-(\Phi(\mathbf w)-\mathbf u)\bigr)$ is continuous and maps the cube $[-1,1]^M$ to itself. By Theorem~\ref{thm:brouwer} it has a fixed point $\mathbf w_*$. For a coordinate $i$, if $-1<w_{*,i}<1$, clipping can return $w_{*,i}$ only when the input equals $w_{*,i}$. Thus $\Phi_i(\mathbf w_*)=1/M$. If $w_{*,i}=1$, the input must be at least $1$, giving $\Phi_i(\mathbf w_*)\le1/M$. If $w_{*,i}=-1$, the input must be at most $-1$, giving $\Phi_i(\mathbf w_*)\ge1/M$. In all three cases $w_{*,i}(\Phi_i(\mathbf w_*)-1/M)=-|\Phi_i(\mathbf w_*)-1/M|$. Summing and using \eqref{eq:support} at the fixed point gives $\sum_i|\Phi_i(\mathbf w_*)-1/M|\le4\varepsilon$.

Fix the weights $\mathbf w_*$ and a label $i$, and abbreviate its load by $\mu_i$. To bound its variance, consider the procedure that computes the label of $v$ by processing only the unprescribed vertices in $B_t(v)$. It ignores previously assigned unprescribed neighbors outside that ball but keeps all constraints from prescribed neighbors. It uses the same $U$ and the same perturbations as the full procedure. The random variables it needs lie in $B_{t+1}(v)$, since the perturbations at a processed vertex are selected from its closed neighborhood.

If the full and truncated procedures assign different labels to $v$, they must use different information about an earlier unprescribed neighbor. Either this neighbor is outside the ball, or its labels differ in the two procedures. In the latter case repeat the argument at that neighbor. The values of $U$ decrease at each step, so the chain must eventually leave $B_t(v)$. Its first $t+1$ edges form a path with decreasing $U$-values. There are at most $d^{t+1}$ candidate paths starting at $v$, and each has the required order with probability $1/(t+2)!$. Hence the two labels differ with probability at most $d^{t+1}/(t+2)!$.

The load is the sum of the indicators of the events that individual vertices are assigned to $i$. For vertices at distance $\ell\ge3$, take $t=\lfloor(\ell-3)/2\rfloor$. Their balls of radius $t+1$ are disjoint, so the two indicators obtained from the truncated procedures are independent. Replacing the indicators in their covariance changes the expectation of their product by at most the sum of the two discrepancy probabilities. It changes the product of their expectations by at most the same sum. Thus their full covariance has absolute value at most $4d^{t+1}/(t+2)!$. For each $v$, there are at most $q^3$ vertices at distance at most two, including $v$, and at most $q^{2t+5}$ vertices at the two distances $2t+3,2t+4$. Vertices in different components have independent outputs. Bounding the variance by the sum of absolute covariances, we obtain
\[
\operatorname{Var}\mu_i\le n\left(q^3+4\sum_{t\ge0}\frac{q^{2t+5}d^{t+1}}{(t+2)!}\right)=O_d(n).
\]
The series converges by the ratio test.

Choose $\varepsilon=n^{-1/3}$. The preceding expectation bound implies $|\mathbb E\mu_i-n/M|\le4n^{2/3}$ for every $i$. Chebyshev's inequality bounds the probability that $|\mu_i-\mathbb E\mu_i|>n^{2/3}$ by $O_d(n^{-1/3})$. Since $M$ is fixed, the union of these $M$ bad events has probability less than one for large $n$. Some assignment therefore has all load errors at most $5n^{2/3}$.

These errors are integers and sum to zero. Match surplus units with deficit units until none remain. Each ordered pair $(i,j)$ needs at most the initial surplus at $i$, hence at most $5n^{2/3}\le k$ moves. Reassign that many vertices of $C_{ij}$ from $i$ to $j$. All their neighbors retain their labels, and no edge joins two different chosen closed neighborhoods, so every move preserves all edges and the original prescription. The resulting loads are exactly $n/M$. All lower bounds on the order used above depend only on $d,\gamma,M$, not on the particular graphs $H,T$ or prescription.
\end{proof}

\subsection{Embedding graphs with many flexible vertices}\label{sec:robust}

\begin{lemma}\label{lem:robust}
Let $d\ge2$, $q=d+1$, and $0<\gamma\le1$. There exist $\nu>0$ and an integer $n_*$ such that the following holds. Let $H$ and $R$ have order $n\ge n_*$, with $\Delta(H)\le d$ and $\Delta(R)\le(1/q+\nu)n$. If at least $\gamma n$ vertices of $H$ are flexible, then $H$ has a spanning embedding into $\overline R$.
\end{lemma}

\begin{proof}
We first divide the host into clusters. We then embed a small number of well-separated vertices into the part of the host not covered by the clusters. Finally, we assign the remaining vertices to clusters by Lemma~\ref{lem:allocation} and embed them by the blow-up lemma.

Use Lemma~\ref{lem:allocation} with flexibility density $\gamma/2$, obtaining $\eta,\kappa$. Choose $\nu=\rho=a=\eta/100$, $K=4qd$, and $L=d(K+1)$, and then choose
\[
0<\beta<\min\left\{\frac1{8q^8}, \frac{\kappa}{8(K+1)(1+d^2)}\right\}.
\]
Apply Theorem~\ref{thm:blowup} with $D=d$, $L$, $\alpha=\beta/2$, $\zeta=a$, and $p=\rho/2$, to obtain $\epsilon_B,\lambda_B$ independently of the number of clusters. We record all smallness requirements before applying regularity. Choose $0<\chi_0<1/4$ so that
\[
\chi_0<\min\left\{\frac{\eta}{100}, \frac{\gamma}{2q^4-\gamma},\frac1{2q^8}, \frac{\kappa}{64dq},\frac{\lambda_B}{16dq}\right\}.
\]
Next choose $\epsilon>0$ so small that
\[
2\epsilon\le\epsilon_B,\qquad \epsilon<\min\left\{\frac{\eta}{16}, \frac{\rho}{8(L+1)},\frac{\chi_0}{2(L+1)}\right\}.
\]
These choices depend only on $d,\gamma$, not on the number of clusters. After regularity has bounded that number, take $n$ sufficiently large that all resulting cluster sizes $m,N$ satisfy
\[
\frac1m<\min\left\{\frac{\eta}{8},\frac{\rho}{8}, \frac{\chi_0}{2}\right\},\qquad \frac{2d}{N}<\min\left\{\frac{\kappa}{16},\frac{\lambda_B}{2}\right\}, \qquad N\ge\frac2\beta.
\]
In particular, for $\chi\le(L+1)\epsilon+1/m$ and $\delta\le L\epsilon+1/m$, these choices imply
\begin{gather*}
\chi<\chi_0\le\eta/100,\qquad \chi(q^4-\gamma/2)<\gamma/2,\qquad q^8(\chi+\beta)<1,\\
\delta<\rho/4<1/2,\qquad \epsilon+\delta(1-\rho/2)<\rho/2,\\
\frac{2dq\chi}{1-\chi}+\frac{2d}{N} <\min\{\kappa/8,\lambda_B\}.
\end{gather*}
For the last bound, $1/(1-\chi)<2$ gives $2dq\chi/(1-\chi)<4dq\chi<\min\{\kappa/16,\lambda_B/4\}$. Thus the requirements used below are simultaneous consequences of this single order of choices. Further fixed lower bounds on $n$ will be imposed only after $M$ has been bounded.

Apply Theorem~\ref{thm:regularity} to $F=\overline R$ with cutoff $\rho$ and $m_0=q$. Let $W_1,\ldots,W_M$ be the main clusters, each of size $m$. Join $i$ and $j$ in $T$ when $(W_i,W_j)$ has positive density in $F'$. Choose $i$ of minimum degree in $T$ and fix $v\in W_i$. Each neighbor of $v$ in $F'$ belongs to $W_0$ or to a cluster adjacent to $i$. Since $\deg_F(v)=n-1-\deg_R(v)$,
\[
m\delta(T)\ge\deg_{F'}(v)-|W_0| >(1-1/q-\nu-\rho-2\epsilon)n-1.
\]
The coefficient of $n$ is positive and $n/m=M+|W_0|/m\ge M$. Dividing by $m$ and subtracting the resulting lower bound from $M$ gives
\[
s=M-\delta(T) <\left(\frac1q+\nu+\rho+2\epsilon\right)M+\frac1m.
\]
Here $\nu+\rho=\eta/50$, $2\epsilon<\eta/8$ and $1/m<\eta/8\le(\eta/8)M$. Since $1/50+1/8+1/8<1/2$, we obtain $s\le(1/q+\eta/2)M$.

For each $i\in[M]$, choose a clique $Q_i$ of order $q$ containing $i$. We can do this so that each vertex of $T$ occurs, other than as the prescribed vertex, in at most $K$ of the cliques. Indeed, at most $(q-1)M=dM$ uses of vertices other than the prescribed vertices occur in total. Before any individual choice, fewer than $dM$ such uses have been made. At that stage fewer than $dM/K=M/(4q)$ labels have already reached $K$ uses. When choosing one more vertex of $Q_i$, adjacency to $i$ and to the vertices already chosen excludes at most $ds$ labels, leaving at least $M-ds\ge3M/(4q)$. Excluding the labels that have already been used $K$ times still leaves a choice. Let $T'$ be the union of these clique edges. Every label belongs to at most $K+1$ chosen cliques, so $\Delta(T')\le d(K+1)=L$.

For each $j$ with $ij\in E(T')$, discard from $W_i$ every vertex with fewer than $(\rho-\epsilon)m$ neighbors in $W_j$, measured in $F'$. Fewer than $\epsilon m$ vertices are discarded for each pair. Indeed, if there were at least $\epsilon m$ of them, their density to $W_j$ would be less than $\rho-\epsilon$, even though regularity makes it at least the original density minus $\epsilon$. Trim further so all retained clusters $V_i$ have the common size $N=\lfloor(1-L\epsilon)m\rfloor$. Thus at most $L\epsilon m+1$ vertices are removed per cluster. Let $E$ contain all other vertices of $F$, let $e=|E|$, and let $\chi=e/n$. Then
\[
MN=(1-\chi)n,\qquad \chi\le(L+1)\epsilon+1/m.
\]
For each $ij\in E(T)$, the pair $(V_i,V_j)$ in $F'$ is $2\epsilon$-regular with density at least $\rho/2$. To verify regularity, let $\delta=(m-N)/m\le L\epsilon+1/m$ and require $\delta\le1/2$. Subsets of retained clusters of relative size at least $2\epsilon$ have original size at least $\epsilon m$. Original regularity, applied both to these subsets and to the retained clusters, bounds the change of their relative densities by $2\epsilon$. In particular, applying regularity to $V_i,V_j$ themselves shows that their density is at least $\rho-\epsilon\ge\rho/2$. For $ij\in E(T')$, each retained vertex has at least $(\rho-\epsilon-\delta)m$ neighbors in the other retained part. This is at least $(\rho/2)N$ once $\epsilon+\delta(1-\rho/2)\le\rho/2$, as guaranteed by the initial choices. We use these retained pairs in $F'$ for the final embedding; they are subgraphs of the blue graph $F$.

For each $x\in E$, define $A_x=\{i:|N_F(x)\cap V_i|\ge aN\}$. For each $i\in[M]\setminus A_x$, $x$ has more than $(1-a)N$ red neighbors in $V_i$. Consequently
\[
|[M]\setminus A_x|\le \frac{(1/q+\nu)M}{(1-a)(1-\chi)}.
\]
The choices $\nu=a=\eta/100$ and $\chi<\chi_0<\eta/100$ ensure that this bound and $s$ are both at most $S=(1/q+\eta)M$. Indeed, with $t=\eta/100$ we have $\chi\le t$ and
\[
\frac{1/q+\nu}{(1-a)(1-\chi)} \le\frac{1/q+t}{1-2t}\le\frac1q+\eta,
\]
where the last inequality follows from $q\ge3$ and $\eta\le1/(4dq)$.

Choose $e+M\lfloor\beta N\rfloor$ centers in $H$ at mutual distance at least eight. Each chosen center forbids at most $q^8$ vertices for future choices, while the requested number is $e+M\lfloor\beta N\rfloor \le\chi n+\beta MN\le(\chi+\beta)n$. The established inequality $q^8(\chi+\beta)<1$ therefore makes the greedy choice possible. Match $e$ centers bijectively to $E$, and call this center set $C_E$. Partition the other centers into sets $B_i$ of size $b=\lfloor\beta N\rfloor$. These will supply the buffers required by Theorem~\ref{thm:blowup}.

For a center assigned to $x\in E$, assign its at most $d$ neighbors to distinct labels forming a clique in $A_x$. While doing this, avoid every label whose current load is at least $2dqe/M+d$. At most $de$ vertices are assigned by all these prescriptions, so fewer than $M/(2q)$ labels can reach this cutoff. For each choice, membership in $A_x$ and adjacency to at most $d-1$ previous labels exclude at most $dS$ labels. At least $3M/(4q)$ are compatible, so the choice remains possible after avoiding the full ones. The final load per label is at most $2dqe/M+2d.$ For a prescribed neighbor assigned to $i$, take the allowed image set to be $N_F(x)\cap V_i$, which has at least $aN$ vertices. No vertex is a neighbor of two exceptional centers, by their separation.

For each center in $B_i$, properly color its induced neighborhood of radius two with $q$ colors by the elementary greedy coloring procedure. Map those colors to the vertices of $Q_i$, with the center assigned to $i$. The ball has at most $1+d+d(d-1)=1+d^2$ vertices. The prescribed balls have no edges between them or to the sets of neighbors of centers in $C_E$, because centers are at distance at least eight. Each label lies in at most $K+1$ cliques $Q_i$, so its load from these balls is at most $(K+1)(1+d^2)b<\kappa N/8$.

Let $H'=H-C_E$, so $|H'|=n-e=MN$. Each surviving deficient vertex is still deficient, since deletion can only decrease its degree. Consider an originally flexible vertex $v$ of degree $d$. If its degree drops, it is deficient in $H'$. If it retains degree $d$, a chosen induced path with center $v$ and a chosen induced path with endpoint $v$ remain as witnesses whenever both avoid $C_E$. Every vertex of these paths is within distance two of $v$, and a path that survives vertex deletion remains induced. Thus every originally flexible vertex that is deleted or loses flexibility belongs to $B_2(C_E)$ in $H$. This set has at most $(1+d+d(d-1))e=(1+d^2)e\le q^4e$ vertices. Consequently the number of flexible vertices in $H'$ is at least $\gamma n-q^4e$, and
\[
\gamma n-q^4e-\frac{\gamma}{2}(n-e) =n\left(\frac{\gamma}{2}-\chi(q^4-\gamma/2)\right)>0.
\]
Lemma~\ref{lem:allocation} therefore applies with flexibility density $\gamma/2$ once its prescription bound is checked. The initial choices give $2\epsilon\le\epsilon_B$ and
\[
\frac{2dqe/M+2d}{N} =\frac{2dq\chi}{1-\chi}+\frac{2d}{N} <\min\{\kappa/8,\lambda_B\}.
\]
In each cluster the two sources of prescriptions each contribute fewer than $\kappa N/8$ vertices, so together they use fewer than $\kappa N/4$. This is below the allowance $\kappa N/2$ in Lemma~\ref{lem:allocation}, which is applied to a graph of order $MN$. By Lemma~\ref{lem:allocation}, the prescription extends to a homomorphism $H'\to T$ with exactly $N$ vertices assigned to every label.

These preimages are independent in $H'$. Every edge of $H'$ joins two preimages whose labels are adjacent in $T$. Each class has at least $b\ge(\beta/2)N$ buffer vertices for large $N$. Every walk of length two starting at such a vertex lies in its prescribed ball, so both edges use $T'$. Only neighbors of exceptional centers have restricted allowed image sets. These sets have size at least $aN$, and their number per class is less than $\lambda_BN$ by the preceding inequality. The pairs indexed by edges of $T$ have the required regularity and density in $F'$. Their regularity parameter is $2\epsilon\le\epsilon_B$ and their density is at least $p=\rho/2$. On $T'$ the minimum degree in each direction is at least $pN$. Thus every hypothesis of Theorem~\ref{thm:blowup} is satisfied. By that theorem, there is an embedding of $H'$ covering all $MN$ retained vertices of $F$. Add the fixed bijection from $C_E$ to $E$. Every edge incident to a vertex of $C_E$ is preserved because the allowed images of its neighbor were restricted to the neighborhood of the assigned vertex of $E$, and there are no edges between the exceptional centers.

The constants preceding regularity depend only on $d,\gamma$. Regularity permits only finitely many $M$, and for each of them the allocation and blow-up lemmas require only a sufficiently large order. Taking the maximum of these finitely many thresholds produces a uniform $n_*$.
\end{proof}

\subsection{Sampling complete cliques}\label{sec:sampling}

\begin{lemma}\label{lem:sampling}
Let $q\ge2$ be an integer and let $\nu>0$. There is an integer $\ell_0=\ell_0(q,\nu)$ such that the following holds whenever $\ell_0\le\ell\le N$. Let $R$ be a red graph with $\Delta(R)\le N$, and suppose that its blue complement $F$ is partitioned into $N$ copies of $K_q$ and a clique $S$ of order $r$, where $0\le r<q$. Then there is a union $U$ of $\ell$ of these copies and $S$ such that
\[
|U|=q\ell+r,\qquad \Delta(R[U])\le(1/q+\nu)|U|.
\]
\end{lemma}

\begin{proof}
Call each of the $N$ specified copies of $K_q$ a tile. If $\ell=N$, the full vertex set works since $\Delta(R)\le N\le(1/q+\nu)(qN+r)$. Assume $N>\ell\ge2$ and sample $\ell$ tiles uniformly.

For a vertex $v$ in a tile $T$, condition on the selection of $T$. Each other tile contributes between $0$ and $q$ red neighbors of $v$. The sum $X_v$ of the contributions from the $\ell-1$ other sampled tiles has conditional mean at most $(\ell-1)N/(N-1)\le\ell$, since the population total is at most $\Delta(R)\le N$. For $v\in S$, let $X_v$ count its red neighbors in all sampled tiles. This time the sample size is $\ell$, the population size is $N$, and $\mathbb E X_v\le\ell$.

Put $u=\nu q\ell/2$. The one-sided estimate of Lemma~\ref{lem:concentration} bounds the probability of $X_v>\ell+u$ by $\exp(-2u^2/(tq^2))$, conditionally in the tile case. The two exponents are
\[
\frac{2u^2}{(\ell-1)q^2} =\frac{\nu^2\ell^2}{2(\ell-1)}\ge\frac{\nu^2\ell}{2}, \qquad \frac{2u^2}{\ell q^2}=\frac{\nu^2\ell}{2}.
\]
Each tile is selected with probability $\ell/N$, and the vertices of $S$ are always present. A union bound over all vertices therefore gives
\[
 \Pr\bigl(X_v>\ell+u\text{ for some selected }v\bigr) \le\bigl(qN\cdot\ell/N+r\bigr)e^{-\nu^2\ell/2}<1
\]
for all sufficiently large $\ell$, uniformly in $N$. In a choice avoiding this event, a tile vertex has no red neighbor in its own tile and at most $r$ in $S$. A vertex of $S$ has no red neighbor in $S$. Thus $\Delta(R[U])\le\ell+u+r$.

Subtracting this last bound from the required one gives
\[
(1/q+\nu)(q\ell+r)-(\ell+u+r) =\frac{\nu q\ell}{2}-r(1-1/q-\nu).
\]
If $1-1/q-\nu\le0$, this is at least $\nu q\ell/2$. If $1-1/q-\nu>0$, then for $\ell\ge2/\nu$ it is at least $q-r>0$. The lower bound on $\ell$ depends only on $q,\nu$.
\end{proof}

\subsection{Reduction to a bounded non-clique part}\label{sec:core-reduction}

We can now isolate the bounded case. Apply Lemma~\ref{lem:robust} with $\gamma=1/2$, obtaining $\nu,n_*$. Choose an integer $A$ at least the sampling threshold and with $qA\ge n_*$. If the saturated graph $H$ has $N-a$ components isomorphic to $K_q$, let
\begin{equation}\label{eq:core-decomposition}
H=G\sqcup(N-a)K_q,\qquad |G|=qa+r,\qquad 0\le a\le N.
\end{equation}
$G$ has no component isomorphic to $K_q$. Every vertex of $G$ is flexible by Proposition~\ref{prop:saturation}; removing other components does not change its degree or path witnesses.

If $a\ge A$, choose $\ell=\min\{2a,N\}$. Then $a\le\ell\le N$, so $G\sqcup(\ell-a)K_q$ uses an available nonnegative number of clique components of $H$. Its order $m=q\ell+r$ is at least $qA\ge n_*$, and its $qa+r$ flexible vertices are at least half its vertices, since $2(qa+r)-m=q(2a-\ell)+r\ge0$. By Lemma~\ref{lem:sampling}, there is a union $U$ of $\ell$ cliques in the fixed partition, together with $S$, such that $|U|=m$ and $\Delta(R[U])\le(1/q+\nu)m$. By Lemma~\ref{lem:robust}, $G\sqcup(\ell-a)K_q$ has a spanning embedding into $F[U]$. Each of the $N-\ell$ untouched cliques of the fixed factor in $F$ then receives one of the $N-\ell$ remaining clique components of $H$. This is a spanning embedding of $H$.

Notice that $qa+r\le m\le2(qa+r)$. Thus this argument applies when the order of $G$ tends to infinity however slowly compared with $n$. It does not require the sampled graph to satisfy the original exact product bound, since the relaxed degree condition of Lemma~\ref{lem:robust} is sufficient. Only the case $a<A$ remains.

\section{Proof of the main theorem}\label{sec:fractional}
\subsection{A finite multipartite construction}
Throughout this section $q\ge2$ is fixed. In the fractional-factor arguments the graph under consideration has $qN$ vertices, and all asymptotic estimates are along sequences with $N\to\infty$. The number $M$ in Lemma~\ref{lem:whole-block} counts the prescribed blocks retained after a round of deletions. In Section~\ref{sec:reservoir}, $N$ counts the cliques of the specified factor. In the final application $n=qN+r$, where $0\le r<q$.

\begin{definition}\label{def:fractional-factor}
A fractional $K_t$-factor assigns a nonnegative weight to each blue $K_t$ so that the weights of the cliques containing a vertex sum to one at every vertex. An ordinary $K_t$-factor gives such weights by using one for its cliques and zero for all others. The external red degree of a vertex in a specified clique is the number of its red neighbors outside that clique.
\end{definition}

\begin{lemma}\label{lem:obstruction}
Fix an integer $q\ge2$ and let $R$ be a red graph on $qN$ vertices with $\Delta(R)\le N+o(N)$. Then either $\overline{R}$ has a fractional $K_q$-factor or $R$ contains a clique $P$ of order $N+o(N)$ whose maximum external red degree is $o(N)$.
\end{lemma}

\begin{proof}
For sufficiently large $N$ a blue $K_q$ exists, since after at most $q-1$ vertices have been chosen, their closed red neighborhoods cover at most $(q-1)(N+o(N))<qN$ vertices. For each blue $K_q$, let its incidence vector have entry one on its vertices and zero elsewhere. A fractional factor exists exactly when $x=N^{-1}\mathbf1$ belongs to the convex hull of these vectors, namely their combinations with nonnegative coefficients summing to one. Here $x$ has $qN$ coordinates, each equal to $1/N$. Indeed, the weights of a fractional factor sum to $N$, so division by $N$ gives a convex combination, and multiplication by $N$ reverses this step.

Suppose that no fractional blue $K_q$-factor exists. The convex hull is compact because it is the convex hull of finitely many vectors. It therefore has a point $y$ nearest to $x$. Let $w=y-x$. Both $x$ and $y$ have coordinate sum $q$, so $\sum_v w(v)=0$ and $w\cdot x=0$. For each vector $z$ in the hull and $0\le t\le1$, the point $y+t(z-y)$ also lies in the hull. Its squared distance to $x$ exceeds that of $y$ by $2t\,w\cdot(z-y)+t^2\|z-y\|^2$. If $w\cdot(z-y)<0$, the difference is negative for sufficiently small positive $t$, contradicting the choice of $y$. Thus $w\cdot z\ge w\cdot y=\|w\|^2>0$. The nonzero vector $w$ has a negative coordinate. Rescale it positively so that
\begin{equation}\label{eq:separator}
\min_vw(v)=-1,\qquad \sum_vw(v)=0,\qquad \sum_{v\in C}w(v)>0\quad\hbox{for every blue }K_q\ C.
\end{equation}
Here $\|w\|$ denotes the Euclidean norm. Let $s=\max\{0,\Delta(R)+1-N\}$, $b=N+s$, $\ell=N-(q-1)s$, and $a(v)=w(v)+1$. Here $s=o(N)$, $a(v)\ge0$, and $\sum_v a(v)=qN$. For sufficiently large $N$, $\ell\ge N/2$. Write $a(B)=\sum_{v\in B}a(v)$.

Since $(q-1)b+\ell=qN$, we can partition the vertices into sets $B_1,\ldots,B_q$ of sizes $b,\ldots,b,\ell$ as follows. Before choosing $B_j$ for $j<q$, there are $(q-j)b+\ell$ vertices left. Choose a root $u_j$ among them. Its closed red neighborhood in the remaining graph has size at most $\Delta(R)+1\le b$. Include this neighborhood in $B_j$ and fill the remaining places with other available vertices. After removing $B_j$, every remaining vertex is distinct from $u_j$ and blue-adjacent to it. The last part $B_q$ consists of the remaining $\ell$ vertices. Choose a root of minimum weight in $B_q$. The roots form a blue $K_q$, and
\[
a(u_q)\le a(B_q)/\ell\le qN/\ell\le2q.
\]

For each part put $E_j=\sum_{v\in B_j}(w(v)-w(u_j))=a(B_j)-|B_j|a(u_j)$. Since the vertex weights sum to zero and $b-\ell=qs$,
\begin{equation}\label{eq:bucket-excess}
\sum_{j=1}^q E_j=-b\sum_{j=1}^q w(u_j)+qs\,w(u_q) \le q(2q-1)s.
\end{equation}
Indeed, \eqref{eq:separator} makes the root sum positive because the roots form a blue $K_q$, and $w(u_q)=a(u_q)-1\le2q-1$. Each minimum-weight root in the remaining graph has $E_j\ge0$.

Fix a vertex $u$ and a first part $B_1$ of size $b$ containing $N_R[u]$. Use $u$ as its root and choose all later roots with minimum remaining weight. Then $E_2,\ldots,E_q\ge0$, so \eqref{eq:bucket-excess} gives
\[
a(N_R[u])\le a(B_1)\le b\,a(u)+q(2q-1)s.
\]
This holds for every choice of padding in $B_1$. If $a(u)=o(1)$, the right-hand side is $o(N)$. Thus $V(R)\setminus N_R[u]$ has total $a$-weight $qN-o(N)$ and average at least $1/2$ for large $N$. Fill the $k=b-|N_R[u]|$ places of $B_1$ with the $k$ largest values outside $N_R[u]$. These values sum to at least $k/2$, hence $k/2\le a(B_1)\le b\,a(u)+q(2q-1)s$. Since $|N_R[u]|=b-k$ and $b=N+s$, setting $\xi=(s+1)/N$ gives
\begin{equation}\label{eq:neighborhood-mass}
a(N_R[u])=O_q((\xi+a(u))N),\qquad |N_R[u]|\ge N-O_q((\xi+a(u))N).
\end{equation}
These bounds are uniform over vertices whose $a$-values are bounded by a common quantity tending to zero.

Suppose now that $u,z$ are blue-adjacent and $a(u),a(z)=o(1)$. We claim
\begin{equation}\label{eq:blue-pair-overlap}
|N_R[u]\cap N_R[z]|=O_q((\xi+a(u)+a(z))N).
\end{equation}
For $q=2$ the two vertices would themselves form a blue $K_2$ with $w(u)+w(z)=a(u)+a(z)-2<0$ for large $N$, contradicting \eqref{eq:separator}. Suppose $q\ge3$. Choose a first part $B_1$ of size $b$ containing $N_R[u]$ and avoiding $z$. This is possible because $z\notin N_R[u]$ and $qN-1\ge b$. Keep this one set $B_1$ fixed in the following two constructions.

First complete $B_1$ with auxiliary parts $\widetilde B_2,\ldots,\widetilde B_q$ whose roots $\tilde u_2,\ldots,\tilde u_q$ have minimum remaining weight. Their excesses are nonnegative, so the first-part estimate above gives $a(B_1)\le b\,a(u)+q(2q-1)s=o(N)$.

In the partition used to estimate the overlap, prescribe $u_2=z$. Put $C=N_R[z]\setminus B_1$. Take a set $B_2$ of size $b$ disjoint from $B_1$ and containing $C$. Choose all roots after $z$ with minimum remaining weight. In \eqref{eq:bucket-excess} we now have $E_1=a(B_1)-b\,a(u)\ge-b\,a(u)$ and $E_j\ge0$ for $j\ge3$. Consequently
\[
a(B_2)=E_2+b\,a(z)\le q(2q-1)s+b\bigl(a(u)+a(z)\bigr).
\]
In particular $a(C)=o(N)$. The vertices outside $B_1\cup C$ have total $a$-weight $qN-o(N)$ and average at least $1/2$. Choose the $b-|C|$ padding vertices of $B_2$ with largest $a$-values in this set. The bound on $a(B_2)$ holds for this choice of padding as well. Its padding vertices contribute at least $(b-|C|)/2$, giving $b-|C|=O_q((\xi+a(u)+a(z))N)$. Finally $N_R[u]\subseteq B_1$ and $|N_R[z]|\le b$, so
\[
|N_R[u]\cap N_R[z]|\le |N_R[z]|-|C|\le b-|C|.
\]
This proves \eqref{eq:blue-pair-overlap}.

Choose $v$ with $a(v)=0$ and set $Q=N_R[v]$. By \eqref{eq:neighborhood-mass} and $|N_R[v]|\le b$, we have $|Q|=N+o(N)$ and $a(Q)=O_q(\xi N)$. Let $\tau=\xi^{1/3}$ and $\lambda=\xi^{1/6}$. Classify each red edge $xz$ with $x\in Q$ and $z\notin Q$ by its two endpoints.
\begin{enumerate}[label=(\roman*)]
\item If $a(x)>\tau$, there are at most $a(Q)/\tau=O_q(\xi N/\tau)=o(N)$ possible vertices $x$. Each has at most $\Delta(R)=O(N)$ red neighbors, giving $o(N^2)$ edges.
\item If $a(x)\le\tau$ and $a(z)>\lambda$, then, for each $x$, \eqref{eq:neighborhood-mass} gives at most $a(N_R[x])/\lambda=O_q((\xi+\tau)N/\lambda)=o(N)$ such neighbors. There are $O(N)$ choices for $x$, giving $o(N^2)$ edges.
\item If $a(x)\le\tau$ and $a(z)\le\lambda$, then $vz$ is blue because $z\notin N_R[v]$. By \eqref{eq:blue-pair-overlap}, $z$ has at most $|N_R[z]\cap N_R[v]|=O_q((\xi+\lambda)N)=o(N)$ red neighbors in $Q$. Summing over the $O_q(N)$ possible vertices $z$ gives $o(N^2)$ edges.
\end{enumerate}
Each red edge leaving $Q$ belongs to exactly one of (i)--(iii). Write $e_\partial=e_R(Q,V(R)\setminus Q)=o(N^2)$ and put $\theta_N=(e_\partial/N^2+1/N)^{1/2}$. At most $e_\partial/(\theta_N N)\le\theta_N N=o(N)$ vertices of $Q$ have more than $\theta_N N$ red neighbors outside $Q$. Remove these vertices and those with $a>\tau$, and denote what remains by $P$. Then $|P|=N+o(N)$. For $x\in P$, \eqref{eq:neighborhood-mass} gives $\deg_R(x)=|N_R[x]|-1\ge N-o(N)$. At most $\theta_N N+|Q\setminus P|=o(N)$ of its red neighbors lie outside $P$.

If $x,y\in P$ were blue-adjacent, inclusion--exclusion in $P$ would give
\[
|N_R(x)\cap N_R(y)\cap P| \ge |N_R(x)\cap P|+|N_R(y)\cap P|-|P| \ge N-o(N).
\]
Since $a(x),a(y)\le\tau$, \eqref{eq:blue-pair-overlap} bounds even $|N_R[x]\cap N_R[y]|$ by $O_q((\xi+2\tau)N)=o(N)$. This contradiction proves that $P$ is a red clique. Its maximum external red degree is at most $\Delta(R)-(|P|-1)=o(N)$.
\end{proof}

\begin{lemma}\label{lem:integer}
Let $S\subset\mathbb Z^t$ be finite and fixed. If the vector sum of a multiset of elements of $S$ has norm at most $K$, some submultiset of $O_S(K+1)$ elements has the same vector sum.
\end{lemma}

\begin{proof}
Use the Euclidean norm; any other fixed norm changes only the constant. Choose a smallest submultiset with the required total. It has no nonempty zero-sum submultiset, since that submultiset could be removed. For every subset $T\subseteq S$ whose convex hull contains zero, choose a nonzero relation $\sum_{v\in T}c_vv=0$ with nonnegative integer coefficients. To justify this choice, take a convex representation of zero with minimum support. Its support is affinely independent. Indeed, an affine dependence on the support would give numbers not all zero that sum to zero and whose weighted sum of the vectors is zero. Add a suitable multiple of these numbers to the positive coefficients, increasing the multiple until the first coefficient reaches zero. This would preserve nonnegativity and the convex representation, with smaller support. Thus the coefficients solve a rational linear system with a unique solution and are rational. Clearing denominators gives the stated integer relation. There are finitely many subsets $T$; choose an integer $B$ larger than every coefficient in all these selected relations.

Call a vector type frequent if it occurs at least $B$ times in the chosen submultiset. The frequent types cannot have zero in their convex hull, since their selected relation would then be a removable zero-sum submultiset. All infrequent types together contribute fewer than $B|S|$ terms and a vector of norm bounded in terms of $S$. If there are $m$ frequent occurrences, their average lies in the convex hull of the frequent types. Every nonempty possible such hull has positive distance from zero, and there are finitely many hulls. Their smallest positive distance is a constant depending only on $S$. Thus the norm of the sum of the frequent terms is at least that constant times $m$, but is also at most $K+O_S(1)$. This bounds $m$, and hence the entire chosen submultiset, by $O_S(K+1)$.
\end{proof}

\begin{lemma}\label{lem:whole-block}
Let $q\ge2$ be an integer. Let $R$ be a red graph on $qN$ vertices with $\Delta(R)\le N+o(N)$, and let its vertex set be partitioned into $N$ prescribed sets of size $q$. One can delete $o(N)$ whole sets of this partition so that the remaining vertices have a fractional blue $K_q$-factor.
\end{lemma}

\begin{proof}
Fix a sequence of instances with $N\to\infty$. We keep a union of prescribed blocks and, inside it, disjoint red cliques $P_1,\ldots,P_p$. At the start of a round the following hold.
\begin{enumerate}[label=(\roman*)]
\item There are $N-o(N)$ retained blocks. Each deleted block was removed in its entirety.
\item We have $0\le p\le q-1$, $|P_i|=N+o(N)$ for every $i$, and every vertex in $P_i$ has $o(N)$ red neighbors in $V(R)\setminus P_i$, uniformly in the vertex and in $i$.
\end{enumerate}
Initially all $N$ blocks remain and $p=0$. After each deletion, we restrict each $P_i$ to the retained vertices. Deleting $o(N)$ whole blocks deletes $o(N)$ vertices since $q$ is fixed. Thus (ii) persists, also for external degrees measured in the original graph. To extend a factor through the cliques, we also need to bound the red degrees from outside vertices into each $P_i$.

Suppose $p>0$. The number $e_0$ of red edges between the union of the $P_i$ and the other retained vertices is $o(N^2)$ by (ii) and $p<q$. Put $\theta=(e_0/N^2+1/N)^{1/2}$. Every outside vertex with more than $\theta N$ red neighbors in at least one $P_i$ contributes more than $\theta N$ to $e_0$. There are at most $e_0/(\theta N)=o(N)$ such vertices. Delete the whole blocks meeting them. Each surviving outside vertex now has at most $\theta N=o(N)$ red neighbors in each $P_i$. Further deletions preserve this upper bound.

We next delete whole blocks, if necessary, so that the order of each $P_i$ equals the number of remaining blocks. Let $M_0=N-o(N)$ be the number of blocks before these further deletions. Associate to each retained block $T$ the vector
\[
 (|T\cap P_1|-1,\ldots,|T\cap P_p|-1)\in\{-1,0,\ldots,q-1\}^p.
\]
The sum has coordinates $|P_i|-M_0=o(N)$. Since $p<q$ is bounded, its norm is $o(N)$. By Lemma~\ref{lem:integer}, some $o(N)$ blocks have this same vector sum. Delete those blocks. With $M$ the new block count, the remaining vectors sum to zero, so each restricted clique has size exactly $M$. For $p=0$, simply retain all $M=N$ blocks.

We may now use the following properties simultaneously. There are $M=N-o(N)$ whole blocks, $|P_i|=M$ for all $i$, and the remaining set $W$ outside the cliques has size $(q-p)M$. Each $P_i$ has maximum external red degree $o(N)$, and every $w\in W$ has $o(N)$ red neighbors in each $P_i$. All these bounds are uniform. We either extend a factor from $W$, or find one more red clique there.

If $W$ has a fractional blue $K_{q-p}$-factor, choose one with rational weights. Such a choice exists because a nonnegative solution of its integer incidence equations with smallest support has linearly independent columns. Otherwise a linear dependence would allow the coefficients to vary without changing any coverage until one positive coefficient became zero. An independent rational system has a rational solution. We extend the factor successively through $P_1,\ldots,P_p$. Just before adjoining $P_i$, every current clique has $t=q-p+i-1$ vertices, and the factor covers $tM$ vertices. Summing the vertex coverage equations gives $t\sum_C\lambda_C=tM$, so the total clique weight is $M$. A vertex of the new part and a current clique are compatible if their union is blue, that is, if the vertex has no red neighbor in the clique. Each new vertex has $o(N)$ red neighbors outside its part. Each such neighbor belongs to cliques of total weight one, so the incompatible cliques have total weight at most $a_N=o(N)$. Conversely, every vertex of a current clique that lies in $W$ has $o(N)$ red neighbors in $P_i$ by the degree bound for outside vertices. Each clique vertex in an earlier part has few such neighbors by the external degree bound. A clique has at most $q$ vertices, so it is incompatible with at most $b_N=o(N)$ vertices of the new part. Both bounds are uniform.

For a nonempty subset $U$ of the new part, if $|U|\le M-a_N$, even one vertex of $U$ has compatible clique weight at least $M-a_N\ge|U|$. If $|U|>M-a_N$, then $a_N+b_N<M$ for large $N$ implies $|U|>b_N$. Every clique is therefore compatible with some vertex of $U$, so its neighboring clique weight is the full $M\ge|U|$. To apply Hall's theorem literally, clear denominators with an integer $D$. Replace each new vertex by $D$ identical copies and each clique of weight $\lambda_C$ by $D\lambda_C$ copies; join copies precisely when their original vertex and clique are compatible. For any subset $U'$ of vertex copies, let $U$ be its projection to the original vertices. All copies of every clique neighboring $U$ neighbor $U'$ as well. The preceding weighted inequality gives at least $D|U|\ge|U'|$ neighbors. By Theorem~\ref{thm:hall}, a matching covers the vertex copies. Both sides have $DM$ copies, so the matching is perfect. Give each matched enlarged clique weight $1/D$, adding contributions if a clique occurs more than once. Every new vertex has $D$ copies, and all $D\lambda_C$ copies of each old clique $C$ are used. Hence each new vertex has coverage one and every old vertex keeps its coverage. Repeating this through $P_1,\ldots,P_p$ gives a fractional blue $K_q$-factor.

If $W$ has no fractional blue $K_{q-p}$-factor, then $q-p\ge2$, since singleton cliques always give a $K_1$-factor. The graph $R[W]$ has order $(q-p)M$ and maximum degree at most $N+o(N)=M+o(M)$. Lemma~\ref{lem:obstruction} gives a red clique $P_{p+1}\subseteq W$ of size $M+o(M)=N+o(N)$. It is disjoint from the earlier cliques and each of its vertices has external red degree in the original graph at most $\Delta(R)-(|P_{p+1}|-1)=o(N)$. Thus (i) and (ii) hold at the start of the next round with $p$ increased by one. The first deletions in that round ensure that every surviving outside vertex has $o(N)$ red neighbors in $P_{p+1}$.

At most $q-1$ cliques are added before $q-p=1$ makes the extension possible. Each round removes $o(N)$ blocks. To see that the total bound holds along the whole input sequence, suppose some fixed positive fraction had to be lost on a subsequence. At each round, finish the instances for which the factor extends and continue on the remaining subsequence. Among finitely many possible stopping rounds, one occurs on a further infinite subsequence. On it the total loss is a sum of at most $q$ terms, each $o(N)$, a contradiction. This proves the lemma.
\end{proof}

\begin{corollary}\label{cor:whole-block}
Let $q\ge2$ be an integer and let $\kappa_0>0$. There exist $\delta>0$ and $N_0$ such that, whenever $N\ge N_0$, every red graph $R$ on $qN$ vertices with $\Delta(R)\le(1+\delta)N$, together with any partition into $N$ prescribed $q$-sets, permits deletion of at most $\kappa_0N$ whole sets so that the remaining vertices have a fractional blue $K_q$-factor.
\end{corollary}

\begin{proof}
Otherwise, for each $j\ge1$, choose a counterexample with $N_j\ge j$ and maximum red degree at most $(1+1/j)N_j$. Along this sequence the maximum red degree is at most $N_j+o(N_j)$. Lemma~\ref{lem:whole-block} therefore gives $o(N_j)$ deletions, eventually fewer than $\kappa_0N_j$, a contradiction.
\end{proof}

\subsection{A multipartite subgraph compatible with the clique factor}\label{sec:reservoir}

\begin{lemma}[Finite products]\label{lem:finite-product}
Fix $0<c\le1$ and positive integers $t,k$. For all sufficiently large $N$, each $\mathcal A\subseteq[N]^t$ of size at least $cN^t$ contains a product $A_1\times\cdots\times A_t$ with $|A_i|=k$ for every $i$. If every tuple of $\mathcal A$ has distinct coordinates, these $t$ sets are pairwise disjoint.
\end{lemma}
\begin{proof}
For $t=1$ it is enough that $cN\ge k$. For $t\ge2$, let $D_x$ be the set of last coordinates extending $x\in[N]^{t-1}$ to a tuple of $\mathcal A$. Since $\sum_x|D_x|\ge cN^t$, the prefixes with $|D_x|<cN/2$ account for at most $(c/2)N^t$ tuples. Each remaining prefix contributes at most $N$, so at least $(c/2)N^{t-1}$ prefixes satisfy $|D_x|\ge cN/2$. Count pairs $(x,A)$ with such a prefix and a $k$-set $A\subseteq D_x$. Some fixed $A_t$ occurs with at least
\[
\frac c2\,\frac{\binom{\lfloor cN/2\rfloor}{k}}{\binom Nk}\,N^{t-1} \ge \frac c2\left(\frac c4\right)^k N^{t-1}
\]
prefixes. For large $N$ each of the $k$ factors in the binomial ratio has numerator at least $cN/4$ and denominator at most $N$. Apply the induction hypothesis to these prefixes, with density $(c/2)(c/4)^k$, and append $A_t$ to the resulting product. Finally, if $A_i$ and $A_j$ shared an element for $i\ne j$, the product would contain a tuple using it in both coordinates. This proves the last assertion.
\end{proof}
\begin{lemma}\label{lem:reservoir}
Let $q\ge2$, $L\ge1$, and $1\le h\le q$ be fixed integers. For all sufficiently large $N$, the following holds. Let $F$ be a graph on $qN$ vertices with a specified $K_q$-factor, and let $R=\overline F$ satisfy $\Delta(R)\le N$. Edges of $F$ are blue and edges of $R$ are red. If $Z\subseteq V(F)$ satisfies $|Z|\ge hN$, then $F$ contains a blue $K_q(L)$ with at least $h$ entire parts in $Z$, and deleting the vertices of this subgraph leaves a $K_q$-factor.
\end{lemma}

\begin{proof}
We first sample a fixed number of the specified cliques. More than half of the samples will support a fractional factor on retained positions, with some factor clique using at least $h$ positions in $Z$. A pattern that occurs on a positive fraction of ordered samples can be realized on a product of sets of cliques by Lemma~\ref{lem:finite-product}. This allows us to use a separate set of actual vertices for each occurrence in the fractional factor after clearing its denominators.

Choose $\kappa_0=1/(16q)$ and the corresponding $\delta,N_0$ from Corollary~\ref{cor:whole-block}. Choose a fixed integer $t\ge N_0$ so large that
\[
q-1\le\delta t/2,\qquad qt\,e^{-\delta^2t/(2q^2)}<1/4,\qquad e^{-t/(8q^2)}<1/4.
\]
All these choices precede the choice of a sufficiently large number $N$ of cliques in the specified factor of $F$. Call the cliques of the specified factor tiles. Sample $t$ of these tiles uniformly and temporarily recolor their internal edges red. Conditional on a vertex's own tile being sampled, its red degree to the other sampled tiles has mean at most $(t-1)N/(N-1)\le t$. It is a sample sum with individual contributions in $[0,q]$. Recoloring its own tile adds exactly $q-1\le\delta t/2$ red neighbors. Lemma~\ref{lem:concentration} therefore bounds the probability that its new degree exceeds $(1+\delta)t$ by $e^{-\delta^2t/(2q^2)}$. Multiplying by its selection probability $t/N$ and summing over $qN$ vertices bounds the probability of any such failure by less than $1/4$.

Mark the vertices belonging to $Z$. The sampled mark count is a sum of $t$ tile mark counts in $[0,q]$, with mean at least $ht$. Its probability of being below $(h-1/4)t$ is at most $e^{-t/(8q^2)}<1/4$. Thus more than half of all samples have both the degree bound and at least $(h-1/4)t$ marks. Apply Corollary~\ref{cor:whole-block} to any such sample, using its $t$ tiles as prescribed blocks. If $d_0\le\kappa_0t$ blocks are deleted and $m=t-d_0$ remain, the retained vertices have a fractional blue $K_q$-factor. Its cliques use at most one vertex from each old tile, since the internal tile edges were made red.

At least $(h-1/4)t-qd_0$ marks remain. Their excess over $(h-1)m$ is at least $(3/4)t-(q-h+1)d_0\ge(3/4-q\kappa_0)t=11t/16>0$. The fractional clique weights sum to $m$. If every positive-weight clique had at most $h-1$ marks, summing its marked-vertex coverages would give at most $(h-1)m$ marks, a contradiction. Hence some positive-weight clique has at least $h$ marked vertices.

Order the vertices of each of the $N$ original tiles once and for all. For an ordered tuple of $t$ distinct tiles, record the mark of each of its $qt$ vertex positions and the color of each edge between different tiles. The internal edges have all been recolored red. Thus the record, or \emph{pattern}, determines both goodness conditions and the recolored graph on the sample. There are at most $P_0=2^{qt+q^2\binom{t}{2}}$ patterns. Each unordered sample has $t!$ orderings, so more than half of the $(N)_t=N(N-1)\cdots(N-t+1)$ ordered tuples are good. For $N\ge2t$, we have $(N)_t\ge(N/2)^t$. Consequently one good pattern occurs on at least $cN^t$ tuples, where $c=1/(2^{t+1}P_0)$.

For each good pattern that can occur, fix its retained tile positions and a rational fractional factor on them. Rational weights exist by the minimum-support argument in Lemma~\ref{lem:whole-block}. The mark-count inequality above applies to this factor as well, so choose one positive-weight clique with at least $h$ marked vertices. For the repeated pattern let $m$ be the number of retained positions and let $D$ clear all factor denominators. A clique of weight $\lambda_C$ now has $D\lambda_C$ occurrences. There are $mD$ occurrences in total, and each retained vertex position lies in exactly $D$ of them.

Apply Lemma~\ref{lem:finite-product} to the tuples of this pattern, with $k=DL$. It gives pairwise disjoint sets $A_1,\ldots,A_t$ of $DL$ tiles each. Every choice of one tile from each set has the same record. Thus a vertex position carries the same mark throughout its set, and each recorded edge color holds for every pair of corresponding vertices from two different sets, since the two chosen tiles can be completed to a tuple in the product.

Fix a retained tile position $i$ and one vertex position in that tile. There are $DL$ actual vertices in this position, one in each tile of $A_i$. Partition these vertices into $D$ groups of size $L$ and give one group to each of the $D$ clique occurrences using the position. Do this at every retained vertex position. Each occurrence receives $q$ groups from distinct tile positions, since every internal tile edge of the sample was recolored red. Each pair of its groups is joined by all blue edges in the original graph. The groups therefore form a blue $K_q(L)$ as a subgraph. The assignments at each position are disjoint, so the $mD$ resulting copies are vertex-disjoint and cover all vertices of the $mDL$ tiles in the retained positions.

Keep one occurrence of the chosen marked clique. At least $h$ of its parts lie entirely in $Z$. In each of the other $mD-1$ copies of $K_q(L)$, index the vertices in each part by $[L]$ and take the $L$ cliques on equal indices. The $N-mDL$ tiles outside the retained positions are intact in the original graph. After deleting the kept $K_q(L)$, these two families give exactly
\[
 (mD-1)L+(N-mDL)=N-L
\]
disjoint blue $K_q$'s, covering all $q(N-L)$ remaining vertices. There are finitely many good patterns for the fixed $q,t$, with one denominator fixed for each. Taking the largest of the corresponding finite-product thresholds makes the required lower bound on $N$ depend only on $q,L,h$.

\end{proof}

\subsection{Completion of the proof}\label{sec:completion}

\begin{proof}[Proof of Theorem~\ref{thm:main}]
Let $d=\Delta(G_1)$ and $q=d+1$, and let $H$ be obtained by adding edges to $G_1$ until no further edge can be added with maximum degree at most $d$. First assume $d\ge2$. The reduction in Section~\ref{sec:core-reduction} handles $a\ge A$ in \eqref{eq:core-decomposition}. Suppose $a<A$. Use the partition of $F$ of Proposition~\ref{prop:initial-tiling}, and let $h=q-r$. The common blue neighborhood of $S$ outside $S$ is $Z=V(F)\setminus\bigcup_{s\in S}N_R[s]$ when $r>0$. For $r=0$, define $Z=V(F)$ and $h=q$. In either case $|Z|\ge n-r(\Delta(R)+1)\ge qN+r-r(N+1)=hN.$ The graph $F-S$ has a specified $K_q$-factor, and its red complement has maximum degree at most $N$, by Proposition~\ref{prop:initial-tiling}. By Lemma~\ref{lem:reservoir}, applied to $F-S$ with $L=A$ and this value of $h$, there is a complete blue $q$-partite subgraph with $L$ vertices per part, at least $h$ parts wholly in $Z$, and a $K_q$-factor on the vertices of $F-S$ outside it.

By Theorem~\ref{thm:HS}, $G$ has an equitable proper $q$-coloring, allowing empty classes. Since $|G|=qa+r$ and $0\le r<q$, exactly $r$ classes have size $a+1$ and $h=q-r$ have size $a$. Assign the $h$ classes of size $a$ to distinct parts contained in $Z$, and assign the $r$ classes of size $a+1$ to the remaining parts. Embed each class injectively in its assigned part. This is possible since $a+1\le A=L$, also when some classes are empty. Every edge of $G$ joins different color classes and hence maps to a blue edge between parts.

Choose one unused vertex from each of the $h$ marked parts. There is one available because these parts contained only $a<L$ vertices of $G$. The chosen vertices are pairwise blue-adjacent and all lie in $Z$, so together with the $r$ vertices of $S$ they form a blue $K_q$. After removing this clique, every reservoir part has exactly $L-a-1$ unused vertices. Number them in each part and group equal numbers across all parts; this gives $L-a-1$ disjoint blue $K_q$'s covering all unused reservoir vertices. Together with the factor outside the reservoir, the number of available cliques is exactly $(N-L)+1+(L-a-1)=N-a,$ the number of clique components of $H$ still to embed. All vertices of $F$ are now used. If $r=0$, the $q$ vertices chosen from the marked parts already form the extra clique. If $a=A-1$, all parts are exhausted after that clique is removed. Thus the same count covers both boundary cases.

For each fixed $d$, the constants $\nu,n_*$ come first, then $A$. The reservoir has fixed parameters $q,L=A,h$; taking the maximum of its thresholds over $h=1,\ldots,q$ removes any dependence on the remainder $r$. Increasing the original order threshold ensures that its tile count $N$ exceeds this maximum. Hence the resulting threshold depends only on $d$.

If $d=0$, every bijection embeds $G_1$. If $d=1$, the initial partition with $q=2$ contains $\lfloor n/2\rfloor$ disjoint blue edges. Assign the matching in $G_1$ to distinct such edges and its isolated vertices to the remaining vertices. Finally, for fixed $k$, take the maximum of the finitely many thresholds for $0\le d\le k$. The embedding of the saturated supergraph $H$ restricts to an embedding of $G_1$, proving the theorem.
\end{proof}
\section*{Declaration of AI use}
ChatGPT was utilized to assist the authors in exploring proof strategies and refining the presentation of this manuscript. All mathematical arguments and proofs in the final manuscript were constructed and verified by the authors, who take full responsibility for all results.

\end{document}